\documentclass[a4paper,10pt]{article}
\usepackage{hyperref}
\usepackage{paper-en}
\usepackage{acts}

\def\thetitle{Finite subsets of CAT(0) spaces}
\def\theauthors{Nina Lebedeva and Anton Petrunin}

\hypersetup{colorlinks=true,
citecolor=black,
linkcolor=black,
anchorcolor=black,
filecolor=black,
menucolor=black,
urlcolor=black,
pdftitle={\thetitle},
pdfauthor={\theauthors}}

\def\ge{\geqslant}
\def\le{\leqslant}

\begin{document}

\title{\thetitle}
\author{\theauthors}
\date{}
\maketitle

\begin{abstract}

We show that no algorithm can decide whether a given finite metric space
admits an isometric embedding into a geodesic $\CAT(0)$ space,
even if all distances are taken from a fixed finite set.

On the other hand, we characterize finite subsets of geodesic
$\CAT(0)$ spaces by an explicit sequence of linear inequalities
in squared distances.
For rational squared distances, this gives a simple algorithm
that stops precisely when no such embedding exists.

We obtain an analogous characterization for geodesic $\CBB(0)$ spaces.

\end{abstract}

\section{Introduction}

We will consider the following two questions, both inspired by a remark of Michael Gromov
\cite[§~15(b)]{gromov2001}.
The second question was also raised by Alexandr Andoni, Assaf Naor, and Ofer Neiman at the beginning of \cite[§5]{ANN}.

\begin{enumerate}[(a)]
\item\label{q:a} Is there an algorithm that decides whether a given finite
metric space  admits an isometric embedding
into a geodesic $\CAT(0)$ space?
\item\label{q:b} Can one characterize finite subsets of geodesic $\CAT(0)$
spaces by an explicit system of inequalities involving only the distances
between the given points?
\end{enumerate}

Since we cannot feed a real number to an algorithm, question \ref{q:a} is not well posed, but the following theorem gives a negative answer to a more restrictive question, which makes perfect sense.

\begin{thm}{Undecidability theorem}\label{thm:undecidability}
For some fixed finite set $D$ of rationals, there is no algorithm that decides whether a given finite metric space with all squared distances in $D$
admits an isometric embedding into a geodesic $\CAT(0)$ space.

In fact, one can take $D=\{0,1,3,4,12,13,15,16\}$.
\end{thm}

Our second result --- the semidecidability theorem~\ref{thm:semidecidability} 
--- gives an affirmative answer to question \ref{q:b}.
It characterizes finite subsets of geodesic $\CAT(0)$ spaces by a sequence of linear inequalities in squared distances.
The sequence of inequalities is generated algorithmically from the midpoint inequality.
Note that the undecidability theorem leaves no hope for such a characterization
in closed form. See also the remarks on few-point sets in the last section.

An observation in \cite[§ 1.4.1]{ANN} extends our characterization to arbitrary metric spaces and allows for a prescribed distortion; see Corollary~\ref{thm:bilip}.

For finite metric spaces with rational squared distances, we can check the inequalities one at a time and stop as soon as one of them fails.
Thus nonembeddability is semidecidable, whereas embeddability is not.
Note that for $n$-point metric spaces with squared distances in $D$, a finite initial segment of our sequence of inequalities suffices,
and by \ref {thm:undecidability} the length of the shortest such segment has no computable upper bound in terms of~$n$.

\paragraph{Outline.}
Section \ref{sec:Midpoint comparison} introduces the formal inequalities needed to state the semidecidability theorem, and in Section \ref{sec:Semidecidability} we prove this theorem.

\medskip

The proof of the undecidability theorem can be read independently.

First we choose a finite presentation $G=\langle\, S\mid R\,\rangle$ with unsolvable word problem; it exists by the Novikov--Boone theorem \cite{novikov1955,boone1958}.
We assume that $S=S^{-1}$.
The elements of $S$ will be called \emph{letters}.
A \emph{word} is a finite string of letters.
Given a word $w$, we will effectively construct a finite list $\mathfrak{M}_w$ of finite metric spaces with squared distances in the set $D$ above such that
\begin{itemize}
\item\label{intro:CAT} If $w=1$ in $G$, then no member of $\mathfrak{M}_w$ embeds isometrically into a geodesic $\CAT(0)$ space.
\item\label{intro:Z} If $w\ne 1$ in $G$, then at least one member of $\mathfrak{M}_w$ embeds isometrically into a fixed geodesic $\CAT(0)$ space $\spc Z$ independent of $w$.
\end{itemize}

Notice that an algorithm solving the embedding problem would solve the word problem in $G$.
Indeed, run it on all members of the list in parallel.
Stop as soon as one answer is yes or all answers are no.

It remains to construct $\spc Z$ and the lists $\mathfrak M_w$ and verify the required properties.
Both constructions are made in a few stages.

In Section~\ref{sec:Small cone} we construct an isometric action of $G$ on an infinite $\CAT(1)$ graph $\Sigma$ and consider the Euclidean cone $\spc{F}$ over $\Sigma$.

In Section~\ref{sec:Diagrams} we associate a diagram with each word $w$.
If $w\ne1$, the diagram can be drawn in $\spc F$.
If $w=1$, it cannot be drawn in any $\CAT(0)$ cone.

In Section~\ref{sec:Metric encoding} we encode diagrams by prescribing distances between certain pairs of points. We use rectangles to encode partial isometries by distances and rhombi to force these isometries to preserve a common subcone.
The following two sections prove the needed properties.

In Section \ref{sec:Final step} we formulate a stronger version of the undecidability theorem and prove it.

\medskip

In the final section we discuss related questions, including the semidecidability theorem for $\CBB(0)$ spaces; see \ref{thm:semidecidability-cbb}.

\section{Midpoint comparison}\label{sec:Midpoint comparison}

Let us denote by $|v-w|$ the distance between points $v$ and $w$, and let $\langle vw\rangle$ be any midpoint between them.

Recall that a geodesic space is $\CAT(0)$ if and only~if
\[0\le 4\cdot|\langle vw\rangle-x|^2
\le 2\cdot|x-v|^2+2\cdot|x-w|^2-|v-w|^2
\eqlbl{eq:cat-inq}\]
for any three points $x$, $v$, and $w$ and any choice of the midpoint $\langle vw\rangle$.
The first inequality holds in any metric space.
The second compares a median with the corresponding median of the Euclidean model triangle.

The only-if part follows from the definition.
Conversely, repeated bisection and continuity give point-on-side comparison, which implies the claim by \cite[9.14(b)]{AKP}.
For each pair $v,w$ it suffices to choose one midpoint $\langle vw\rangle$ for which the inequality holds for all $x$.
Indeed, substituting any other midpoint for $x$ shows that the two coincide.

\paragraph{Formal inequalities.}
Let us derive more inequalities from \ref{eq:cat-inq} by a formal algebraic procedure.

Start with a finite set of \emph{labels} $F_1$.
Each label $v\in F_1$ is a \emph{term} of \emph{degree} one.
Given any two terms $v$ and $w$, we may form a new term $\langle vw\rangle$ that will be called a \emph{formal midpoint}.
We assume that $\langle vw\rangle=\langle wv\rangle$ and its \emph{degree} is the sum of the degrees of $v$ and $w$.
The set of all terms of degree at most $n$ will be denoted by $F_n$, so $F_\infty$ is the set of all terms.

For any two terms $v$ and $w$, introduce a formal symbol $[v,w]$.
Given terms $x$, $v$, and $w$, we can always write two \emph{basic inequalities}:
\[0\le 4\cdot [\langle vw\rangle,x]\le 2\cdot[x,v]+2\cdot[x,w]-[v,w],
\eqlbl{eq:basic-cat}\]
which encode \ref{eq:cat-inq}.
We can add them, multiply by positive rationals, apply the identities $[v,w]=[w,v]$ and $[v,v]\z=0$, cancel common terms, and move terms from one side to the other.
We call any inequality obtained this way a \emph{formal inequality}.

This way we might get a \emph{midpoint-free} formal inequality;
that is, after cancellation all remaining terms have degree one.
For example, the quadrilateral inequality can be encoded as
\begin{align*}
[x,y]+[v,w]&\le [x,v]+[x,w]+[y,v]+[y,w]
\intertext{and it can be obtained from the following basic inequalities:}
4\cdot [\langle vw\rangle,x]&\le 2\cdot[x,v]+2\cdot[x,w]-[v,w],\\
4\cdot [\langle vw\rangle,y]&\le 2\cdot[y,v]+2\cdot[y,w]-[v,w],\\
8\cdot [\langle vw\rangle,\langle xy\rangle]&\le 4\cdot [\langle vw\rangle,x]+4\cdot [\langle vw\rangle,y]-2\cdot[x,y],\\
0&\le 8\cdot [\langle vw\rangle,\langle xy\rangle].
\end{align*}

Note that if we assign a point in a geodesic $\CAT(0)$ space to each label and interpret formal midpoints recursively as midpoints, then every formal inequality holds if we substitute $|v-w|^2$ for $[v,w]$.

\section{Semidecidability}\label{sec:Semidecidability}

Recall that $F_1$ is a finite set.
A \emph{table} (or \emph{$F_1$-table}) is a function $T\colon F_1\times F_1\to \mathbb{R}$ such that $T(v,v)=0$ and $T(v,w)=T(w,v)$ for any $v,w\in F_1$.

We say that $T$ is a $\CAT(0)$ table if one can label some points of a geodesic $\CAT(0)$ space by elements of $F_1$ so that $T(v,w)=|v-w|^2$ for any $v,w\in F_1$; different labels may correspond to the same point.

\begin{thm}{Semidecidability theorem}\label{thm:semidecidability}
A table is $\CAT(0)$ if and only if it satisfies all midpoint-free formal inequalities obtained from \ref{eq:basic-cat}.
\end{thm}

The entries of the table are a priori arbitrary real numbers, subject only to symmetry and zero diagonal.
In particular, we do not assume the triangle inequality for the corresponding distances.

Each formal inequality can be written in a \emph{reduced form} $A\le B$,
with positive coefficients and no symbol $[v,w]$ on both sides.
The following corollary is almost immediate from \cite[§ 1.4.1, Proposition 3 and Remark 4]{ANN} and the theorem above.

\begin{thm}{Corollary}\label{thm:bilip}
Let $L\ge 1$.
A metric space $\spc{X}$ embeds with distortion at most $L$ into a
geodesic $\CAT(0)$ space if and only if every finite tuple in $\spc{X}$ satisfies
$A\le L^2\cdot B$ for each midpoint-free formal inequality $A\le B$ in reduced form.
\end{thm}

For $L=1$ it gives an extension of the theorem to arbitrary metric spaces.

\paragraph{Proof of \ref{thm:semidecidability}.}
The only-if part follows since any formal inequality corresponds to a valid inequality in every geodesic $\CAT(0)$ space.

Suppose now that an $F_1$-table $T$ satisfies all midpoint-free formal inequalities.
Substituting $x=v$ in \ref{eq:basic-cat} gives $0\le 4\cdot[\langle vw\rangle,v]\le [v,w]$.
In particular, $T(v,w)\ge 0$ for any $v,w\in F_1$.

\parit{Assignment.}
We will assign a real value to each symbol $[v,w]$ with $v,w\in F_\infty$ so that
the assignment satisfies all formal inequalities, $[v,w]\z=T(v,w)$ for any $v,w\in F_1$,
and $[v,v]=0$ and $[v,w]=[w,v]$ for any $v,w\in F_\infty$.

Let $M$ be the largest entry of $T$.
Let $K_0$ be the space of all symmetric assignments with values in $[0,M]$ and zero diagonal that extend $T$.
It is compact in the product topology.
For $n\ge 1$, let $K_n$ be the closed subset of $K_0$ defined by all basic inequalities \ref{eq:basic-cat} involving only terms in $F_n$.
Clearly,
\[K_0\supset K_1\supset K_2\supset\ldots\]

Let us show that $K_n\ne\varnothing$ for every positive integer $n$.
By compactness, this will imply that $K_\infty=\bigcap_n K_n$ is nonempty.

First disregard the upper bound $M$ and consider only the variables $[v,w]$ with $v,w\in F_n$.
Keep the formal inequalities $[v,w]\ge 0$ for all these variables.
We can eliminate one unknown at a time by comparing each of its lower bounds with each of its upper bounds.
Observe that this procedure produces only formal inequalities.
Thus we arrive at a finite system of midpoint-free formal inequalities.
By assumption, all of them hold.
Therefore the original system has a solution.
Now, since
\[[\langle vw\rangle,x]\le\tfrac12\cdot([v,x]+[w,x]),\]
induction on the sum of degrees shows that all the entries of this solution are at most $M$.

Now any element of $K_\infty$ gives us the required assignment.

\parit{Metric.}
Since $[v,w]\ge 0$, we can set $|v-w|\df\sqrt{[v,w]}$.
Let us show that this defines a semimetric on $F_\infty$.

By construction, \ref{eq:cat-inq} holds for any $x$, $v$, and $w$ in $F_\infty$.
Substituting $v$, $w$, and $\langle vw\rangle$ for $x$, we get
\[|v-\langle vw\rangle|=|w-\langle vw\rangle|=\tfrac12\cdot|v-w|.\]

Choose two terms $v$ and $w$;
define
\[\gamma(0)=v,\quad \gamma(1)=w,\quad\text{and}\quad\gamma(\tfrac k{2^n})=\langle \gamma(\tfrac {k-1}{2^n})\,\gamma(\tfrac {k+1}{2^n})\rangle\]
assuming that $\tfrac k{2^n}\in [0,1]$, where $n$ is a positive integer and $k$ is odd.
This defines $\gamma(t)$ for any dyadic rational $t\in [0,1]$;
repeatedly applying \ref{eq:cat-inq}, we also get
\[|x-\gamma(t)|^2\le (1-t)\cdot|x-v|^2+t\cdot|x-w|^2-t\cdot(1-t)\cdot |v-w|^2.\]

If $|v-w|> |x-v|+|x-w|$, then the inequality would not hold for $t$ between
$\tfrac{|x-v|}{|v-w|}$ and $1-\tfrac{|x-w|}{|v-w|}$.
Thus $F_\infty$ is a semimetric space.

\parit{Completion.}
Let us pass to the metric space corresponding to $F_\infty$, but keep the same notation $F_\infty$.
Applying \ref{eq:cat-inq} twice, we get
\[2\cdot|\langle xv\rangle-\langle xw\rangle|
\le |v-w|.\]
Hence the midpoint operation extends continuously
to the completion $\bar F_\infty$.
Now $\bar F_\infty$ is complete and has midpoints.
By Menger's lemma \cite[2.13]{AKP}, $\bar F_\infty$ is geodesic.

Finally, \ref{eq:cat-inq} passes to the limit,
so $\bar F_\infty$ is $\CAT(0)$.
\qeds

%\paragraph{Proof of \ref{thm:bilip}.}
%For a fixed number of labels, the midpoint-free formal inequalities form a cone over the positive rationals.
%By the semidecidability theorem and the bipolar theorem, every homogeneous linear inequality in squared distances valid in geodesic $\CAT(0)$ spaces is a limit of these inequalities.
%Passing to reduced form amounts to taking the positive and negative parts of the coefficient vector, a continuous operation.
%Thus the corollary follows from \cite[Proposition 3 and Remark 4]{ANN}.
%\qeds

\section{Small cone}\label{sec:Small cone}

\begin{thm}{Lemma}\label{lem:small-cone}
Given a group $G$ with a finite set of generators $S$, there is a connected graph $\Sigma$ with distinguished vertices $p_1,\dots,p_n$ and an action $G\acts \Sigma$ such that
\begin{enumerate}[(a)]
\item\label{lem:small-cone:6} Any cycle in $\Sigma$ has at least 6 edges.
\item\label{lem:small-cone:rhombus} For any nontrivial element $g\in G$ and any vertex $p$, every path from $p$ to $g\cdot p$ has at least 3 edges.
\item\label{lem:small-cone:fund-dom} Every vertex of $\Sigma$ can be written as $g\cdot p_i$ for some $g\in G$ and some $i$.
\item\label{lem:small-cone:path} For each $p_i$ and each $s\in S$, the vertex $s\cdot p_i$ is adjacent to two distinct vertices $p_j$ and $p_k$.
\end{enumerate}
\end{thm}

\paragraph{Proof.}
We need a finite connected $d$-regular bipartite graph $\Gamma$ without quadrangles, where $d$ is even and sufficiently large.

Let $\Gamma$ be the incidence graph of the projective plane over a field of odd prime order larger than $10\cdot|S|$.
This graph is bipartite and has no quadrangles since two points determine a unique line.
Each vertex has large even degree (larger than $10\cdot|S|$).

Orient the edges of $\Gamma$ along an Euler circuit.
Reserve the edges by which the circuit first reaches each new vertex; they form a spanning tree.
At each vertex we still have at least $2\cdot|S|$ incoming edges to label.
Label two of them by each $s\in S$.
Label all other edges, including those of the tree, by~$1$.

Number the vertices of $\Gamma$ from $1$ to $n$.
Construct a graph $\Sigma$ with $\Vert\Sigma\z=G\times\Vert\Gamma$ by lifting each edge of $\Gamma$, including those labeled by $1$, according to the rule
\[\text{if}\qquad
j\xrightarrow{a}i,
\quad\text{then}\qquad
(g,j)\xrightarrow{a}(g\cdot a,i)
\quad\text{for all }g\in G.\]
Note that $h\cdot(g,i)=(h\cdot g,i)$ defines a left action on $\Sigma$.
Forget the orientations and labels.

The tree connects all vertices with the same first coordinate, and the letters generate $G$.
Hence $\Sigma$ is connected.
The projection $\Sigma\to\Gamma$ is a covering.
Thus \ref{lem:small-cone:6} holds, and so does \ref{lem:small-cone:rhombus}, since a shortest path between distinct lifts of a vertex projects to a closed walk with no backtracking.

Set $p_i=(1,i)$.
Then \ref{lem:small-cone:fund-dom} is clear.
For \ref{lem:small-cone:path}, take the two edges labeled by $s$ entering $i$.
If they start at $j$ and $k$, their lifts ending at $(s,i)$ start at $p_j$ and $p_k$.
In particular, $j$ and $k$ can be found from the labeled graph $\Gamma$ alone.
\qeds

Now we interpret the lemma geometrically.

\begin{thm}{Proposition}\label{prop:small-cone}
Given a group $G$ with a finite set of generators $S$, there is a $\CAT(0)$ cone $\spc{F}$ with a finite set of unit vectors $p_1,\dots,p_n$ and an isometric action $G\acts \spc{F}$ such that
\begin{enumerate}[(a)]
\item\label{prop:small-cone:H} For each $s\in S$ and each $i$, there are $j,k$ such that
\[|p_j-s\cdot p_i|=|p_k-s\cdot p_i|=1,
\quad\text{and}\quad
|p_j-p_k|=\sqrt3.\]
\item\label{prop:small-cone:opposite} The tip $o\in \spc{F}$ is the midpoint of $p_i$ and $g\cdot p_i$ for every $p_i$ and every nontrivial $g\in G$.
\end{enumerate}
\end{thm}

\paragraph{Proof.}
We can assume that $S=S^{-1}$.

Let $\Sigma$ be the graph constructed in \ref{lem:small-cone}.
Give each edge of $\Sigma$ length $\tfrac\pi3$.
By \ref{lem:small-cone}\ref{lem:small-cone:6}, every cycle in $\Sigma$ has length at least $2\cdot\pi$.
Thus $\Sigma$ is $\CAT(1)$ and its Euclidean cone $\spc{F}=\Cone\Sigma$ is $\CAT(0)$.

The action of $G$ extends to $\spc{F}$ by isometries.
We identify each vertex with the corresponding unit vector.
Part \ref{prop:small-cone:opposite} follows from \ref{lem:small-cone}\ref{lem:small-cone:rhombus}.
Note that the squared distance in $\spc{F}$ between any two vertices belongs to $\{0,1,3,4\}$.

The path from $p_j$ to $p_k$ via $s\cdot p_i$ in \ref{lem:small-cone}\ref{lem:small-cone:path} is a shortest path of length $\tfrac{2\cdot\pi}3$ in~$\Sigma$.
In the flat sector over this path, $o,p_j,s\cdot p_i,p_k$ form a rhombus made of two unit equilateral triangles.
This proves \ref{prop:small-cone:H}.
\qeds

The point of the construction is that the diagonals of this rhombus have the same midpoint.
Thus $\tfrac12\cdot(s\cdot p_i)=\langle p_jp_k\rangle$;
recall that $\langle p_jp_k\rangle$ denotes a midpoint of $p_j$ and $p_k$.

In particular, if $H$ is the convex hull of $\{p_1,\dots,p_n\}$, then
$\tfrac12\cdot(s\cdot H)\subset H$ for every $s\in S$.
For the symmetric generating set used in the construction, $H$ contains a nontrivial initial segment of every ray from $o$.
Indeed, by iteration and \ref{lem:small-cone}\ref{lem:small-cone:fund-dom}, $H$ meets every vertex ray away from $o$.
This is reminiscent of the example of a noncompact closed convex hull due to Ariel Goodwin \cite{goodwin2026,lytchak2026} (altho in our case $H$ turns out to be compact).

\section{Diagrams}\label{sec:Diagrams}

Fix a finite presentation $G=\langle\, S\mid R\,\rangle$ of a group with unsolvable word problem.
We take the alphabet $S$ to be symmetric and include both relators $ss^{-1}$ and $s^{-1}s$ in $R$ for every $s\in S$.

A \emph{diagram} consists of a finite list of labels $p,q,x,\ldots$ and conditions of the following three types:
\[
p\xrightarrow{s}q,
\qquad
\langle p q\rangle=\langle ox\rangle,
\qquad
\langle p q\rangle=o,
\]
where $s\in S$.
To \emph{draw} a diagram, assign unit vectors in a $\CAT(0)$ cone $\spc V$ with tip $o$ to its labels, allowing repetitions.
The midpoint conditions prescribe the rhombi and opposite pairs from \ref{prop:small-cone}.
All arrows labeled by the same letter must extend to a single tip-preserving isometry between the convex subcones generated by their tails and heads, respectively.

Given a word $w$, we will construct a diagram that admits a drawing if and only if $w\ne1$ in $G$.

For each $s$ and $i$, prescribe
\[
p_i\xrightarrow{s}q_{s,i},
\qquad
\langle p_jp_k\rangle=\langle o q_{s,i}\rangle,
\]
where $j$ and $k$ are as in \ref{prop:small-cone}\ref{prop:small-cone:H}.
For each relator in $R$, add a closed path spelling this relator at each $p_i$.
Finally, add a path spelling the given word $w$ starting at $p_1$ and require its ends to be opposite.
Here we read words from right to left.
Use fresh labels for all intermediate points and for the endpoint of the word path if $w$ is nonempty.

Let $\spc F=\Cone\Sigma$ be the cone constructed in the proof of \ref{prop:small-cone}.
A drawing of a diagram in $\spc F$  will be called \emph{standard} if all its vectors are vertices of $\Sigma$ and $q=s\cdot p$ for each arrow $p\xrightarrow{s}q$.

If $w\ne1$ in $G$, the constructed action of $G$ on $\spc F$ gives a standard drawing of our diagram.
Indeed, all the relator paths close up, and the word path joins $p_1$ to $w\cdot p_1$, which is opposite to $p_1$.

Conversely, let $P$ be the convex subcone generated by $p_1,\dots,p_n$ in any drawing.
Each $q_{s,i}$ lies in $P$ since $\tfrac12\cdot q_{s,i}=\langle p_jp_k\rangle$.
Thus each letter maps $P$ isometrically into itself.
Each relator fixes all $p_i$ and hence fixes $P$ pointwise.
In particular, the maps for $s$ and $s^{-1}$ are mutually inverse on $P$.
Thus we get an action of $G$ on this subcone.
Since $w$ takes $p_1$ to an opposite vector, $w\ne1$.

It remains to encode the arrows in purely metric terms.
We will add extra labels and prescribe only some of the distances.
Trying all possible completions with squared distances in $D$ will give a finite list of metric spaces $\mathfrak M_w$.

The encoding has to satisfy two requirements.
\begin{itemize}
\item \emph{Realizability.}
Our standard drawing in $\spc{F}$ must admit the required metric decoration.
For this purpose we construct a larger cone $\spc Z$.
\item \emph{Rigidity.}
From any realization of the resulting distance constraints in a geodesic $\CAT(0)$ space we must recover a drawing of the original diagram in a tangent cone.
Here we use rigidity of flat rectangles.
\end{itemize}

\section{Metric encoding}\label{sec:Metric encoding}

We will use a finite list of labels, including $o$, and prescribe distances between some pairs of labels.
Different labels may represent the same point.

First, replace each condition $\langle pq\rangle=\langle ox\rangle$ by
\[|p-x|=|q-x|=1,
\qquad
|p-q|=\sqrt3.\]
For each condition $\langle pq\rangle=o$, prescribe $|p-q|=2$.

\paragraph{Points and distances.}
By prescribing a rectangle $XYVW$ of size $a\times b$ we mean prescribing all six distances between its vertices so that they agree with those in a Euclidean rectangle with sides $XY$ and $YV$ of lengths $a$ and $b$ respectively.
Set
\[a=\sqrt3.\]
The choice of this constant will be explained later.

Introduce two labels $A$ and $B$ and prescribe
\[|o-A|=|o-B|=a,\qquad |A-B|=2\cdot a.\]

For each label $p$ in the diagram, introduce two labels $p_A$ and $p_B$ and prescribe a rectangle $ABp_Bp_A$ of size $2\cdot a\times1$.

Think of $p$ as the midpoint of $p_A$ and $p_B$.
Note that $p$ itself does not appear on our list of labels.

To encode a distance $|p-q|=d$, prescribe a rectangle $p_Ap_Bq_Bq_A$ of size $2\cdot a\times d$.

\paragraph{Arrows.}
For each letter $s\in S$, introduce a label $C_s$ and prescribe
\[|o-C_s|=a,
\qquad
|A-C_s|=|B-C_s|=2\cdot a.\]

To encode an arrow $p\xrightarrow{s}q$, introduce one more label $z$ and prescribe two rectangles
\[AC_szp_A
\qquad\text{and}\qquad
C_sBq_Bz,\]
both of size $2\cdot a\times1$.

Note that all arrows labeled by $s$ share the same $C_s$, but each has its own $z$.

Intuitively, we may think of the arrow $p\xrightarrow{s}q$ as a composition of four shifts
\[
\begin{array}{ccccccccc}
p&\mapsto&p_A&\mapsto&z&\mapsto&q_B&\mapsto&q\\
o&\mapsto&A&\mapsto&C_s&\mapsto&B&\mapsto&o.
\end{array}
\]
The second row describes what happens to $o$ under the same shifts.

This completes the description of the metric encoding.

\begin{figure}[t!]
\centering
\vskip-0mm
\includegraphics{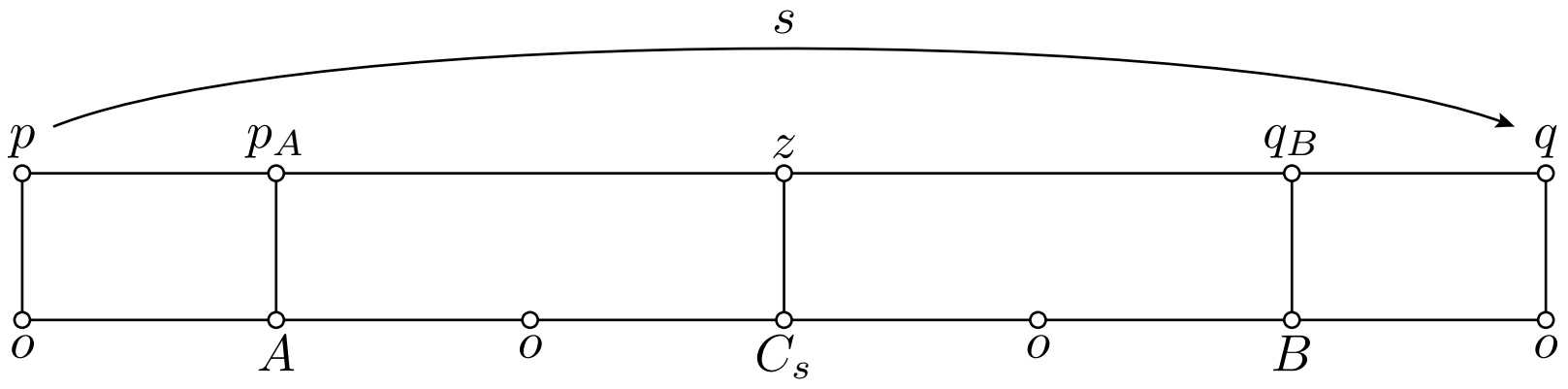}
\vskip-0mm
\caption{Two whole rectangles and two half-rectangles.}\label{fig:2+2/2}
\end{figure}

\section{Rigidity}

\begin{thm}{Rigidity lemma}\label{lem:rigidity}
Suppose that the metric encoding of a diagram admits a realization in a geodesic $\CAT(0)$ space $\spc X$.
Then the original diagram admits a drawing in the tangent cone $\spc V=\mathrm{T}_o\spc X$.
Moreover, this drawing is given by $p\mapsto\log_o\langle p_Ap_B\rangle$.
\end{thm}

\paragraph{Proof.}
Recall that if four points in a geodesic $\CAT(0)$ space have the same mutual distances as the vertices of a Euclidean parallelogram, then their convex hull is isometric to this parallelogram.

Set $p=\langle p_Ap_B\rangle$ for each $p$ in the diagram.
By construction, $|o-p|=1$ and these points satisfy all the prescribed distance constraints.
In particular, each midpoint condition $\langle pq\rangle=\langle ox\rangle$ is satisfied since $o,p,x,q$ form a flat rhombus.
The conditions $\langle pq\rangle=o$ are satisfied as well.

Pass to the tangent cone $\spc V=\mathrm{T}_o\spc X$.
Let us keep the same notation for the images of points under $\log_o$.
Note that $\log_o$ is distance preserving on any flat convex set containing $o$.
In particular, the rhombi and the rectangles with bases $AB$, $AC_s$, and $C_sB$ survive this passage.
The rectangles $p_Ap_Bq_Bq_A$ have already served their purpose.

It remains to check the condition on the arrows.

Consider all our rectangles with a common base $UV$ such that $o=\langle UV\rangle$.
Applying homotheties centered at $o$, we can extend each of these rectangles to a flat half-plane.
All these half-planes have the same boundary line $\ell$.

By the splitting theorem for the parallel set of a line, all these half-planes lie in a convex subset of $\spc V$ that splits as $\ell\times\spc Y$.
Therefore we can shift all these rectangles simultaneously in the direction of $\ell$.

Fix a letter $s$.
Applying this observation to the bases $AB$, $AC_s$, $C_sB$, and again $AB$, we can perform the four shifts
\[
\begin{array}{ccccccccc}
p&\mapsto&p_A&\mapsto&z&\mapsto&q_B&\mapsto&q\\
o&\mapsto&A&\mapsto&C_s&\mapsto&B&\mapsto&o
\end{array}
\]
simultaneously for all arrows $p\xrightarrow{s}q$.

Each shift maps the convex hull of one column isometrically onto the convex hull of the next column.
Their composition fixes $o$.
Therefore it extends by homotheties centered at $o$ to an isometry between the convex subcones generated by the tails and heads of all arrows labeled by $s$.

Thus we obtain a drawing of the original diagram in $\spc V$.
\qeds

\section{Realizability}

\begin{thm}{Realizability lemma}\label{lem:realizability}
Let $\spc F=\Cone\Sigma$ be the cone constructed in the proof of \ref{prop:small-cone}.

There is a 3-dimensional Euclidean $\CAT(0)$ cone $\spc Z$ containing $\spc F$ as a subcone with the same tip $o$ and having the following property.

Suppose a diagram admits a standard drawing in $\spc F$.
Then for any such drawing, the metric encoding of the diagram admits a realization in $\spc Z$ such that $p=\langle p_Ap_B\rangle$ for each label $p$ of the diagram,
and all squared distances between labels of the encoding belong to $D=\{0,1,3,4,12,13,15,16\}$.
\end{thm}

\paragraph{Proof.}
Start with the product $\RR\times\spc F$ and identify $\spc F$ with $\{0\}\times\spc F$.
Set
\[A=(-a,o),\qquad B=(a,o),\]
and
\[p_A=(-a,p),\qquad p_B=(a,p)\]
for each $p$ in the diagram.

This takes care of all the prescribed rectangles except those encoding the arrows.

For each letter $s$, we want to provide a detour from $A$ to $B$ via $C_s$.
Moving directly from $A$ to $B$ along the first factor, we get from $p_A$ to $p_B$.
Taking the detour, we should get from $p_A$ to $q_B$, where $q=s\cdot p$.

To this end we will use two more copies of $\RR\times\spc F$, one for $AC_s$ and one for $C_sB$.
Let us call these copies \emph{blocks}.

Let us see how to glue two blocks at $A$.
It is natural to identify the two copies of the unit ball in $\{-a\}\times\spc F$ centered at $A$.
Since we want the resulting space to be a cone, we identify the entire subcones spanned by these balls.

This leads us to consider the following two convex subcones in each block
\[K_\pm=\set{(t,f)\in\RR\times\spc F}{\pm t\ge a\cdot|f|}.\]
Here $|f|$ is the distance from $f$ to the tip of $\spc F$.

It will be convenient to have a block for each pair of distinct points among $A$, $B$, and the $C_s$, $s\in S$.
This way any two labeled points will lie in a common block, which will simplify the calculation of distances.

Consider the complete graph $\Delta$ with vertices $A,B$ and $C_s$ for all $s\in S$.
Order the endpoints of the edges as $AB$, $AC_s$, $C_sB$, and arbitrarily for the remaining edges.
To each edge $UV$ of $\Delta$ assign a block $\RR\times\spc F$ with $K_-$ and $K_+$ assigned to $U$ and $V$ respectively.

At each vertex other than $B$, glue together all the subcones assigned to this vertex by identifying points with the same $|t|$ and $f$.
At $B$ use the block $AB$ as a reference and identify
\[(t,f)_{C_sB}\sim(t,s\cdot f)_{AB}.\]

More precisely, we perform the described gluings on the unit links of the blocks.
Denote the resulting space equipped with the induced length metric by $\spc L$ and set $\spc Z=\Cone\spc L$.

Let us first finish the proof modulo the following.

\begin{thm}{Claim}
The cone $\spc Z$ is $\CAT(0)$
and each block embeds isometrically into~$\spc Z$.
\end{thm}

Set
\[C_s=(a,o)_{AC_s}=(-a,o)_{C_sB}.\]
For each arrow $p\xrightarrow{s}q$, set
\[z=(a,p)_{AC_s}=(-a,p)_{C_sB}.\]
Since
\[(a,p)_{C_sB}=(a,s\cdot p)_{AB}=q_B,\]
we get the required rectangles $AC_szp_A$ and $C_sBq_Bz$ in the corresponding blocks.

It remains to observe that any two labeled points
lie in a common block.
Indeed, each labeled point other than $o$ lies in the subcone of a vertex of $\Delta$, and any two distinct vertices are joined by an edge.
In this block, their first coordinates belong to $\{-a,0,a\}$
and their second coordinates are either the tip of $\spc F$
or vertices of $\Sigma$.
Note that the action of $G$ preserves both the tip
and the set of vertices.

Therefore, the squared distance between two labeled points
distinct from $o$ belongs to
\[\{0,1,3,4\}\quad\text{or}\quad
4\cdot a^2+\{0,1,3,4\},\]
depending on whether their first coordinates agree or not.
The squared distance from $o$ is either $a^2$ or $a^2+1$.
Since $a=\sqrt3$, we can take
\[D=\{0,1,3,4,12,13,15,16\}.\]
\qedsf

\paragraph{Proof of the claim.}
The unit link of each block is a spherical suspension over $\Sigma$.
In particular, it is $\CAT(1)$.

The subcones $K_+$ and $K_-$ cut out two closed balls of radius $\tfrac\pi6=\arctan\tfrac1a$ centered at the poles of the suspension.
In particular, these balls are convex and the distance between them is $\tfrac{2\cdot\pi}3$.
(This explains our choice of $a$, since three such gaps add up to $2\cdot\pi$.)

Equip each edge of $\Delta$ with length $\tfrac{2\cdot\pi}3$.
Observe that there is a natural short map $\spc L\to\Delta$ that collapses each of the balls to the corresponding vertex and maps the remaining part of each suspension onto the corresponding edge according to latitude.

Let $\tilde\Delta$ be the universal covering tree of $\Delta$.
Pulling back this covering along $\spc L\to\Delta$ gives a covering $\tilde{\spc L}\to\spc L$.
In other words, we repeat the same gluing construction over $\tilde\Delta$.

By Reshetnyak's gluing theorem \cite[9.39]{AKP}, the part of $\tilde{\spc L}$ over any finite subtree of $\tilde\Delta$ is $\CAT(1)$.
Since every bounded subset of $\tilde{\spc L}$
projects into a finite subtree of $\tilde\Delta$, the same holds for the whole $\tilde{\spc L}$.

Note that any two distinct lifts of the same point in $\spc L$
lie at distance at least $2\cdot\pi$ from each other.
Indeed, the same holds for their projections to $\tilde\Delta$
since every cycle in $\Delta$ has length at least $2\cdot\pi$.

It follows that any two paths of length less than $\pi$
with common endpoints in $\spc L$,
lifted from the same point, have the same endpoint.
Therefore, any two points at distance less than $\pi$
in $\spc L$ can be joined by a shortest path.
Moreover, any geodesic triangle of perimeter less than $2\cdot\pi$
lifts to a geodesic triangle in $\tilde{\spc L}$.
Hence $\spc L$ is $\CAT(1)$.

By the same gluing theorem, each suspension embeds isometrically
into $\tilde{\spc L}$.
Since its diameter is $\pi$,
the covering projection preserves all distances within this suspension.

It follows that $\spc Z=\Cone\spc L$ is $\CAT(0)$
and each block embeds isometrically into $\spc Z$.
\qeds

\section{Final step}\label{sec:Final step}

We are ready to prove the following theorem.

\begin{thm}{Theorem}\label{thm:undecidability+}
Let $G=\langle\, S\mid R\,\rangle$ be a finite presentation of a group with unsolvable word problem, with $S=S^{-1}$.
Then there exist a 3-dimensional Euclidean $\CAT(0)$ cone $\spc Z$ and an algorithm that, given a word $w$ in $S$, produces a finite list $\mathfrak{M}_w$ of finite metric spaces such that the following hold.
\begin{enumerate}
\item All squared distances in spaces of $\mathfrak{M}_w$ belong to $\{0,$ $1,$ $3,$ $4,$ $12,$ $13,$ $15,$ $16\}$.
\item If $w=1$ in $G$, then no member of $\mathfrak{M}_w$ embeds isometrically into a geodesic $\CAT(0)$ space.
\item If $w\ne 1$ in $G$, then at least one member of $\mathfrak{M}_w$ embeds isometrically into~$\spc Z$.
\end{enumerate}
\end{thm}

\paragraph{Proof of \ref{thm:undecidability} modulo \ref{thm:undecidability+}.}
Suppose there is an algorithm that solves the embedding problem.
Then by \ref{thm:undecidability+} it solves the word problem in $G$, which leads to a contradiction.

Indeed, run the algorithm on all members of the list in parallel.
Stop as soon as one answer is yes or all answers are no.
\qeds

\paragraph{Proof of \ref{thm:undecidability+}.}
Given a word $w$, construct the corresponding diagram
and its metric encoding.
Fill in the missing squared distances in all possible ways
by elements of $\{0,$ $1,$ $3,$ $4,$ $12,$ $13,$ $15,$ $16\}$.
Take square roots, keep only the resulting semimetrics,
and identify labels at zero distance from each other.
This gives the required finite list $\mathfrak M_w$.

Indeed, if $w=1$, then by the rigidity lemma
no member of $\mathfrak M_w$ admits an isometric embedding
into a geodesic $\CAT(0)$ space.
If $w\ne1$, then by the realizability lemma
at least one member of $\mathfrak M_w$
admits an isometric embedding into $\spc Z$.
\qeds

\section{Remarks}

\parbf{About nonnegative curvature.}
The proof of the semidecidability theorem applies to $\CBB(0)$ spaces.
Namely we have the following theorem.
Together, the two semidecidability theorems answer both parts of the question in \cite[10.21]{AKP} for $\kappa=0$.

\begin{thm}{Semidecidability theorem}\label{thm:semidecidability-cbb}
A table is $\CBB(0)$ if and only if it satisfies all midpoint-free formal inequalities obtained from the basic inequalities
\[0\le 2\cdot[x,v]+2\cdot[x,w]-[v,w] \le 4\cdot[\langle vw\rangle,x].
\eqlbl{eq:cbb-inq}\]

\end{thm}

We say that an $F_1$-table $T$ is $\CBB(0)$ if one can label some points of a geodesic $\CBB(0)$ space by elements of $F_1$ so that $T(v,w)=|v-w|^2$ for any $v,w\in F_1$.

\paragraph{Changes in the proof of \ref{thm:semidecidability}.}
Note that the basic inequalities \ref{eq:cbb-inq} encode the following two inequalities
\[0\le 2\cdot|x-v|^2+2\cdot|x-w|^2-|v-w|^2
\le 4\cdot|\langle vw\rangle-x|^2
\eqlbl{eq:cbb-inq-old}\]
that are valid in $\CBB(0)$ spaces.

Taking $x=v$, $x=w$, and $x=\langle vw\rangle$, we get
\[0\le[v,w]\quad\text{and}\quad [\langle vw\rangle,v]=[\langle vw\rangle,w]=\tfrac 14\cdot [v,w]. \eqlbl{eq:twocbb}\]
In particular, we can define $|v-w|\df\sqrt{[v,w]}$ and use \ref{eq:cbb-inq-old} later on.

Furthermore, by \ref{eq:cbb-inq} and \ref{eq:twocbb} we have $[\langle vw\rangle,x]\le 2\cdot [v,x]+\tfrac12\cdot [v,w]$.
By induction we have
\[[v,w]\le M\cdot 10^{\deg v+\deg w}\]
for any assignment.
This inequality must be used to define $K_0$ (instead of $[v,w]\le M$ in the $\CAT(0)$ case).

For dyadic $t\in[0,1]$, define $\gamma(t)$ as before.
Repeatedly applying \ref{eq:cbb-inq-old}, we get
\[(1-t)\cdot|x-v|^2+t\cdot|x-w|^2-t\cdot(1-t)\cdot |v-w|^2\le |x-\gamma(t)|^2.\]
Applying this inequality for $x=v$, $x=w$, and $x=\gamma(t)$, we get
\[|v-\gamma(t)|=t\cdot|v-w|\quad\text{and}\quad |w-\gamma(t)|=(1-t)\cdot|v-w|.\]
Therefore, by \ref{eq:cbb-inq-old},
\[|x-\gamma(t)|^2\le 2\cdot |x-v|^2+2\cdot t^2\cdot|v-w|^2.\]
These inequalities imply
\[t\cdot|x-w|^2
\le
(1+t)\cdot |x-v|^2+t\cdot(1+t)\cdot|v-w|^2,\]
for any dyadic $t\in [0,1]$.
Thus $|x-v|\le |v-w|$ implies $|x-w|\le |x-v|+|v-w|$, and the triangle inequality follows.

Finally, instead of completion $\bar F_\infty$ we have to pass to its ultracompletion $F_\infty^\omega$.
We obtain a geodesic space with a choice of midpoint $\langle vw\rangle$ for each pair of points $v,w \in F_\infty^\omega$
such that \ref{eq:cbb-inq-old} holds for any point $x\in F_\infty^\omega$.

This is sufficient to conclude that $F_\infty^\omega$ is $\CBB(0)$; we did not find this statement in the literature and decided to leave it as an exercise.
Hint: By successive bisection, choose a geodesic satisfying point-on-side comparison for each pair of points.
Suppose $z$ lies between $x$ and $y$ and $w$ is an interior point of the chosen geodesic $[xz]$.
Show that the chosen  geodesic $[wy]$ contains $z$.
(Compare to \cite[8.11]{AKP}.)
\qeds

%Repeating the standard proof \cite[8.14]{AKP} for this choice of geodesic implies that $F_\infty^\omega$ is $\CBB(0)$.
%??? \cite[10.21]{AKP}

%By successive bisection, for each pair of points we can choose a geodesic satisfying point-on-side comparison for all third points.
%In what follows we use only these geodesics.

%Given $p,x,y,z$ and a small $t>0$, choose $q$ on a geodesic $[pz]$ so that $|p-q|\z=t\cdot|q-z|$.
%Let $u$ and $v$ be the points at parameter $2\cdot t$ on $[qx]$ and $[qy]$, respectively.

%Applying point-on-side comparison first to $[pz]$ and then to $[qx]$, we get
%\[|p-u|^2\le t^2\cdot (6\cdot|q-x|^2+3\cdot|q-z|^2-2\cdot|x-z|^2),\]
%and similarly for $v$.
%Since
%\[4\cdot t^2\cdot|x-y|^2\le |u-v|^2 \le 2\cdot|p-u|^2+2\cdot|p-v|^2,\]
%dividing by $t^2$ and passing to the limit as $t\to0$, we get precisely the inequality in \cite[8.20]{AKP}.
%Thus $F_\infty^\omega$ is $\CBB(0)$.

Corollary~\ref{thm:bilip} extends to $\CBB(0)$ spaces as well.
The problem of finding such families of quadratic metric inequalities for both signs of curvature was discussed in \cite[§~1.4]{ANN} and \cite[§~1.4]{EMN}.

\begin{thm}{Question}
What about the undecidability theorem for $\CBB(0)$ spaces?
\end{thm}

\paragraph{Few-point sets.}
For 4-point subsets of $\CAT(0)$ and $\CBB(0)$ spaces, the characterization goes back to Abraham Wald \cite{wald1935}; see also \cite[4.2]{LPZ}.

For 5-point sets, such characterizations were given by
Tetsu Toyoda \cite{toyoda2020,lebedeva-petrunin2021}
and the authors \cite{lebedeva-petrunin-2024}, respectively.

Namely, a 5-point metric space admits an isometric embedding into a geodesic $\CAT(0)$ space if and only if each of its 4-point subsets does \cite{toyoda2020,lebedeva-petrunin2021}.
By an example of the first author, the analogous statement for 6-point spaces is false (see the arXiv version of \cite[§~7]{AKP2011}).
Tetsu Toyoda \cite{toyoda2026} showed that the 6-point example satisfies all the inequalities in \cite[§~5.1]{ANN}.

In the $\CBB(0)$ case the picture is similar.
For 5-point sets, it is sufficient to check the Lang--Schroeder--Sturm inequalities \cite{lebedeva-petrunin-2024},
but for 6-point sets this is not sufficient.
An example was constructed by Sergei Ivanov \cite[§ 7]{AKP2011}.

For 6-point sets, we have conjectural characterizations
in both cases \cite[6.1 and 6.3]{lebedeva-petrunin2021}.
In the $\CAT(0)$ case, we expect that the octahedron comparison
is necessary and sufficient.
The necessity was proved by Jihun Kim \cite{kim2026}.

We suspect that the sets of $\CAT(0)$ and $\CBB(0)$ tables are not semialgebraic even for seven labels.

\paragraph{Compact ambient space.}
As Ariel Goodwin showed \cite{goodwin2026,lytchak2026},
a geodesic $\CAT(0)$ space might have finite sets with noncompact closed convex hull.
Combining this example with our results naturally leads to the following.

\begin{thm}{Conjecture}
Any finite subset of a geodesic $\CAT(0)$ space admits an isometric embedding into a compact geodesic $\CAT(0)$ space.
\end{thm}

In the notation of the proof of \ref{thm:semidecidability}, the conjecture says that for every $\CAT(0)$ table there is an assignment in $K_\infty$ for which $\bar F_\infty$ is compact.
From the construction in the undecidability theorem one can extract a finite subset of a geodesic $\CAT(0)$ space with a distinguished point $o$ such that under any isometric embedding into a geodesic $\CAT(0)$ space, the tangent cone at the image of $o$ is not locally compact.

\paragraph{Acknowledgments.}
The first author thanks Saint Petersburg State University for supporting this research (Pure ID 161726127, application ID 159547043).
The second author thanks OpenAI for free access to its models under the ChatGPT for Academic Researchers program.
We used AI (GPT-6.3 Astra) at all stages of this work.

{\sloppy
\def\emph{\textit}
\printbibliography[heading=bibintoc]

@inproceedings {AKP2011,
    AUTHOR = {Alexander, S. and Kapovitch, V. and Petrunin, A.},
     TITLE = {Alexandrov meets {K}irszbraun},
 BOOKTITLE = {Proceedings of the {G}\"okova {G}eometry-{T}opology
              {C}onference 2010},
     PAGES = {88--109},
 PUBLISHER = {Int. Press, Somerville, MA},
      YEAR = {2011},
      ISBN = {978-1-57146-226-8},
   MRCLASS = {53C23},
  MRNUMBER = {2931882},
MRREVIEWER = {Koichi\ Nagano},
  eprint    = {1012.5636},
  eprinttype = {arxiv}
}

@book{AKP,
  author    = {Alexander, S. and Kapovitch, V. and Petrunin, A.},
  title     = {{Alexandrov} geometry: foundations},
  series    = {Graduate Studies in Mathematics},
  volume    = {236},
  %publisher = {American Mathematical Society},
  address   = {Providence, RI},
  year      = {2024},
  doi       = {10.1090/gsm/236},
 % eprint    = {1903.08539},
 % eprinttype = {arxiv}
}

@article{ANN,
  author  = {Andoni, A. and Naor, A. and Neiman, O.},
  title   = {Snowflake universality of {Wasserstein} spaces},
  journal = {Ann. Sci. \'{E}c. Norm. Sup\'{e}r. (4)},
  volume  = {51},
  number  = {3},
  year    = {2018},
  pages   = {657--700},
  doi     = {10.24033/asens.2363}
}

@article {boone1958,
    AUTHOR = {Boone, W.},
     TITLE = {The word problem},
   JOURNAL = {Proc. Nat. Acad. Sci. U.S.A.},
  FJOURNAL = {Proceedings of the National Academy of Sciences of the United
              States of America},
    VOLUME = {44},
      YEAR = {1958},
     PAGES = {1061--1065},
      ISSN = {0027-8424},
   MRCLASS = {20.00},
  MRNUMBER = {101267},
MRREVIEWER = {R.\ C.\ Lyndon},
       DOI = {10.1073/pnas.44.10.1061},
      % URL = {https://doi.org/10.1073/pnas.44.10.1061},
}

@article{EMN,
  author  = {Eskenazis, A. and Mendel, M. and Naor, A.},
  title   = {Nonpositive curvature is not coarsely universal},
  journal = {Invent. Math.},
  volume  = {217},
  number  = {3},
  year    = {2019},
  pages   = {833--886},
  doi     = {10.1007/s00222-019-00878-1}
}

@unpublished{kim2026,
  author = {J. Kim},
  title  = {Octahedron comparison in geodesic {CAT(0)} spaces: An exact computer-assisted proof candidate},
  year   = {2026},
  note   = {Version 0.1.0},
  doi    = {10.5281/zenodo.21772560},
  url    = {https://github.com/shblue21/petrunin-o3-comparison-proof-candidate}
}

@article {lebedeva-petrunin2021,
    AUTHOR = {Lebedeva, N. and Petrunin, A.},
     TITLE = {5-point {CAT(0)} spaces after {T}etsu {T}oyoda},
   JOURNAL = {Anal. Geom. Metr. Spaces},
  FJOURNAL = {Analysis and Geometry in Metric Spaces},
    VOLUME = {9},
      YEAR = {2021},
    NUMBER = {1},
     PAGES = {160--166},
      ISSN = {2299-3274},
   MRCLASS = {53C23 (51F99)},
  MRNUMBER = {4298102},
       DOI = {10.1515/agms-2020-0126},
       %URL = {https://doi.org/10.1515/agms-2020-0126},
}

@article {lebedeva-petrunin-2024,
    AUTHOR = {Lebedeva, N. and Petrunin, A.},
     TITLE = {Five-point {T}oponogov theorem},
   JOURNAL = {Int. Math. Res. Not. IMRN},
  FJOURNAL = {International Mathematics Research Notices. IMRN},
      YEAR = {2024},
    NUMBER = {5},
     PAGES = {3601--3624},
      ISSN = {1073-7928,1687-0247},
   MRCLASS = {53C21},
  MRNUMBER = {4714328},
       DOI = {10.1093/imrn/rnad027},
      % URL = {https://doi.org/10.1093/imrn/rnad027},
}

@misc{LPZ,
      title={Quadratic metric comparisons},
      author={N. Lebedeva and A. Petrunin and V. Zolotov},
      year={2026},
      eprint={2512.03353},
      archivePrefix={arXiv},
      primaryClass={math.DG},
     % url={https://arxiv.org/abs/2512.03353},
}

@misc{goodwin2026,
      title={A finite set with noncompact closed convex hull in a Hadamard space},
      author={A. Goodwin},
      year={2026},
      eprint={2609.06455},
      archivePrefix={arXiv},
      primaryClass={math.MG},
      %URL={https://arxiv.org/abs/2609.06455},
}

@article{gromov2001,
  author  = {Gromov, M.},
  title   = {{$\mathrm{CAT}(\kappa)$}-spaces: construction and concentration},
  journal = {Zap. Nauchn. Sem. POMI},
  volume  = {280},
  year    = {2001},
  pages   = {101--140},
 % url     = {https://www.mathnet.ru/eng/znsl1471}
}

@misc{lytchak2026,
      title={Non-compact convex hulls in CAT(0) spaces revisited},
      author={A. Lytchak},
      year={2026},
      eprint={2609.12189},
      archivePrefix={arXiv},
      primaryClass={math.MG},
      %URL={https://arxiv.org/abs/2609.12189},
}

@book {novikov1955,
    AUTHOR = {Новиков П. С.},
     TITLE = {Об алгоритмической неразрешимости проблемы тождества слов в теории групп},
    SERIES = {Труды Математического института имени В. А. Стеклова},
    VOLUME = {44},
      YEAR = {1955},
     PAGES = {3---143},
language={russian},
hyphenation={russian}
}

@article{toyoda2020,
    AUTHOR = {Toyoda, T.},
     TITLE = {An intrinsic characterization of five points in a
              {CAT}(0) space},
   JOURNAL = {Anal. Geom. Metr. Spaces},
  FJOURNAL = {Analysis and Geometry in Metric Spaces},
    VOLUME = {8},
      YEAR = {2020},
    NUMBER = {1},
     PAGES = {114--165},
   MRCLASS = {53C23 (51F99)},
  MRNUMBER = {4141370},
       DOI = {10.1515/agms-2020-0111},
       %URL = {https://doi.org/10.1515/agms-2020-0111},
}

@article{toyoda2026,
   title={The Andoni–Naor–Neiman inequalities and isometric embeddability into a CAT(0) space},
   ISSN={1793-7167},
   %url={http://dx.doi.org/10.1142/S1793525326500299},
   DOI={10.1142/s1793525326500299},
   journal={J. Topol. Anal.},
   FJOURNAL ={Journal of Topology and Analysis},
  % publisher={World Scientific Pub Co Pte Ltd},
   author={Toyoda, T.},
   year={2026},
   month=Apr, pages={1–20}
   }

@article{wald1935,
	author = {Wald, A.},
	hyphenation = {german},
	journal = {Ergebnisse eines mathematischen Kolloquiums},
	language = {german},
	pages = {24--46},
	title = {Begr\"undung einer Koordinatenlosen Differentialgeometrie der Fl\"achen},
	volume = {6},
	year = {1936}
	}
\fussy
}

\end{document}